\documentclass[11pt]{amsart}
\usepackage[a4paper,textwidth=160mm,textheight=235mm,headheight=0.5cm,centering]{geometry}
\usepackage[utf8]{inputenc}
\usepackage{amsmath,amsthm,amssymb,mathtools,mathrsfs}
\usepackage{enumerate}
\numberwithin{equation}{section}
\allowdisplaybreaks[4]

\newtheorem{theorem}{Theorem}[section]
\newtheorem{proposition}[theorem]{Proposition}
\newtheorem{cor}[theorem]{Corollary}
\newtheorem{lemma}[theorem]{Lemma}
\theoremstyle{definition}
\newtheorem{definition}[theorem]{Definition}
\theoremstyle{remark}
\newtheorem{remark}[theorem]{Remark}

\newcommand{\Rk}{\mathbb{R}^n_{k,+}}
\usepackage[colorlinks=true,linkcolor=magenta,citecolor=magenta,urlcolor=magenta]{hyperref}

\begin{document}

\title[Laplace--Bessel operators on weighted variable exponent spaces]
{Maximal, singular and fractional operators generated by the Laplace--Bessel translation on weighted variable Lebesgue spaces}

\author{Ismail Ekincioglu}
\address{Department of Mathematics, Istanbul Medeniyet University, Istanbul, Turkey}
\email{ismail.ekincioglu@medeniyet.edu.tr}

\begin{abstract}
Let $\Rk=\{x\in\mathbb{R}^n:x_1,\dots,x_k>0\}$ carry the measure $d\mu_\gamma(x)=x_1^{\gamma_1}\cdots x_k^{\gamma_k}\,dx$, $\gamma_i>0$, and let $T^y$ be the generalized translation associated with the Laplace--Bessel operator. We study the $B$-maximal operator, $B$-singular integrals, including the Riesz--Bessel transforms, the fractional $B$-maximal operator and the $B$-Riesz potential on weighted variable exponent spaces $L_{p(\cdot),\gamma}(w)$. The common geometric input is a two-sided estimate for the angular measure of the set where the generalized translation stays in a ball. It shows that the $B$-maximal operator is pointwise equivalent to the Hardy--Littlewood maximal operator of the space of homogeneous type $(\Rk,|\cdot|,\mu_\gamma)$, and that the kernel $T^zK(x)$ of a $B$-singular integral with Lipschitz angular part is a Calder\'on--Zygmund kernel on this space. Together with a Fourier--Bessel multiplier estimate, which gives $L_{2,\gamma}$-boundedness of $B$-singular integrals for all $k$ and all $\gamma$, this yields the following for log-H\"older exponents $p$ with $1<p^-\le p^+<\infty$: the $B$-maximal operator is bounded on $L_{p(\cdot),\gamma}(w)$ if and only if $w\in A_{p(\cdot)}(\mu_\gamma)$, and every such $B$-singular integral is bounded on $L_{p(\cdot),\gamma}(w)$ for all $w\in A_{p(\cdot)}(\mu_\gamma)$. We also prove a Sobolev-type theorem for the $B$-Riesz potential, with the homogeneous dimension $Q=n+|\gamma|$.
\end{abstract}

\maketitle



\section{Introduction}

Function spaces with variable exponents have attracted considerable attention over the last decades. The spaces $L^{p(x)}$ and $W^{1,p(x)}$ were introduced in their modern form by Kov\'a\v{c}ik and R\'akosn\'{\i}k \cite{Kovacik1991}, and the theory was systematically developed in \cite{CruzUribeFiorenza2013,Diening2011}; applications include electrorheological fluids \cite{Ruzicka2000} and image restoration \cite{Chen2006}. A central problem is the boundedness of the Hardy--Littlewood maximal operator. On $\mathbb{R}^n$ it was solved by Diening \cite{Diening2004} under a local log-H\"older condition on bounded domains, and by Cruz-Uribe, Fiorenza and Neugebauer \cite{CruzUribe2003} and Nekvinda \cite{Nekvinda2004} on $\mathbb{R}^n$ with a decay condition at infinity; see also \cite{CruzUribe2006,Diening2009}. Weighted inequalities with the variable Muckenhoupt condition $A_{p(\cdot)}$ were obtained by Cruz-Uribe, Fiorenza and Neugebauer \cite{CruzUribeFN2012} and by Cruz-Uribe, Diening and H\"ast\"o \cite{CruzUribeDH2011}. The theory extends to metric measure spaces \cite{HarjulehtoHastoPere2004}, in particular to unbounded spaces with a doubling measure \cite{AdamowiczHH2015}, and weighted inequalities for the maximal operator hold on spaces of homogeneous type \cite{CruzUribeCummings}.

Another direction concerns operators generated by generalized translations. The generalized translation associated with the Bessel operator goes back to Levitan \cite{Levitan1951}. Multidimensional singular integrals generated by it ($B$-singular integrals) were introduced by Kipriyanov and Klyuchantsev, who proved their boundedness in $L_{p,\gamma}$ \cite{Klyuchantsev1970a,Klyuchantsev1970}; see also \cite{Kipriyanov1997,elina}. Weighted estimates were obtained by Aliev and Gadzhiev \cite{AG94} and in \cite{Ekinciozlu2005} for radial weights, and in \cite{Ekinciozlu2010,GI13} for more general weights; see also \cite{Ekinciozlu1997}. The $B$-maximal function and fractional integrals associated with the Bessel operator were studied by Guliyev \cite{Guliyev2003}, and Riesz potentials generated by the generalized translation in \cite{Serbetci2004}. For variable exponents without weights, the $B_n$-maximal operator and $B_n$-singular integrals were considered in \cite{ekincioglu2020bn}, the generalized translation operator in \cite{ekincioglu2021boundedness}, and variable exponent Lorentz spaces in \cite{AykolKaya2023}.

In this paper we consider the multi-axial setting of $k$ Bessel variables. Let $1\le k\le n$, $\gamma=(\gamma_1,\dots,\gamma_k)\in(0,\infty)^k$, $|\gamma|=\gamma_1+\dots+\gamma_k$, $Q=n+|\gamma|$, and
\[
\Rk=\{x=(x',x'')\in\mathbb{R}^k\times\mathbb{R}^{n-k}:\ x_1>0,\dots,x_k>0\},\qquad d\mu_\gamma(x)=\prod_{i=1}^kx_i^{\gamma_i}\,dx ,
\]
with the Laplace--Bessel operator
\[
\Delta_B=\sum_{i=1}^k\Big(\frac{\partial^2}{\partial x_i^2}+\frac{\gamma_i}{x_i}\frac{\partial}{\partial x_i}\Big)+\sum_{j=k+1}^n\frac{\partial^2}{\partial x_j^2}
\]
and its generalized translation $T^y$ (Section~\ref{sec:prelim}). The case $k=1$ (after relabelling the variables) is the classical setting of the operator $B_n$ \cite{Guliyev2003,ekincioglu2020bn}, and $k=n$ is the purely Bessel case.

\subsection{Main results}
Let $X=(\Rk,|\cdot|,\mu_\gamma)$; it is a space of homogeneous type (Lemma~\ref{lem:ballmeasure}). The weighted variable exponent space $L_{p(\cdot),\gamma}(w)$, the class $\mathcal P^{\log}$ of log-H\"older exponents and the class $A_{p(\cdot)}(\mu_\gamma)$ of weights are defined in Section~\ref{sec:varexp}. The operators are:
\begin{itemize}
\item the $B$-maximal operator $M_\gamma f(x)=\sup_{r>0}|B(0,r)|_\gamma^{-1}\int_{B(0,r)}T^y|f|(x)\,d\mu_\gamma(y)$ (Definition~\ref{def:Bmax});
\item the $B$-singular integral $T_\Omega f(x)=\lim_{\varepsilon\to0}\int_{\{|y|>\varepsilon\}}T^yf(x)\,\Omega(y/|y|)|y|^{-Q}\,d\mu_\gamma(y)$, with $\Omega$ Lipschitz on $S_+=\{\theta\in S^{n-1}:\theta_1,\dots,\theta_k\ge0\}$ and satisfying the cancellation condition \eqref{eq:cancel}; in particular the Riesz--Bessel transforms $R_j$, $k<j\le n$;
\item the fractional $B$-maximal operator $M^\gamma_\alpha$ and the $B$-Riesz potential $I^\gamma_\alpha$, $0<\alpha<Q$ (Section~\ref{sec:frac}).
\end{itemize}

\begin{theorem}\label{thm:A}
\begin{enumerate}[\rm(a)]
\item There are $c,C>0$ such that $c\,Mf\le M_\gamma f\le C\,Mf$ pointwise for every measurable $f$, where $M$ is the centred Hardy--Littlewood maximal operator of $X$.
\item If $p\in\mathcal P^{\log}$ and $p^->1$ (with $p^+=\infty$ allowed), then $M_\gamma$ is bounded on $L_{p(\cdot),\gamma}$.
\item If $p\in\mathcal P^{\log}$ and $1<p^-\le p^+<\infty$, then $M_\gamma$ is bounded on $L_{p(\cdot),\gamma}(w)$ if and only if $w\in A_{p(\cdot)}(\mu_\gamma)$.
\end{enumerate}
\end{theorem}

\begin{theorem}\label{thm:B}
Let $\Omega$ be Lipschitz on $S_+$ and satisfy \eqref{eq:cancel}. Let $p\in\mathcal P^{\log}$ with $1<p^-\le p^+<\infty$ and $w\in A_{p(\cdot)}(\mu_\gamma)$. Then
\[
\|(T_\Omega f)\,w\|_{p(\cdot),\gamma}\le C\,\|f\,w\|_{p(\cdot),\gamma}.
\]
In particular, this holds for the Riesz--Bessel transforms $R_j$, $k<j\le n$, and for $T_\Omega$ on $L_p(v\,d\mu_\gamma)$, $v\in A_p(\mu_\gamma)$, $1<p<\infty$.
\end{theorem}

\begin{theorem}\label{thm:C}
Let $0<\alpha<Q$, let $p\in\mathcal P^{\log}$ with $1<p^-\le p^+<Q/\alpha$, and let $\frac1{q(\cdot)}=\frac1{p(\cdot)}-\frac\alpha Q$. Then $M^\gamma_\alpha$ and $I^\gamma_\alpha$ are bounded from $L_{p(\cdot),\gamma}$ to $L_{q(\cdot),\gamma}$. If $p^-=1$, then $I^\gamma_\alpha$ is of weak type $(p(\cdot),q(\cdot))$.
\end{theorem}

Theorem~\ref{thm:A} is Theorem~\ref{thm:pointwise}, Theorem~\ref{thm:maxvar} and Theorem~\ref{thm:weighted}. Theorem~\ref{thm:B} is Theorem~\ref{thm:main} together with Proposition~\ref{prop:H}, Corollary~\ref{cor:Riesz} and Corollary~\ref{cor:constantsing}. Theorem~\ref{thm:C} is Theorems~\ref{thm:fracmax} and~\ref{thm:Riesz}; for constant exponents it recovers the sufficiency part of the Hardy--Littlewood--Sobolev theorem for $B$-Riesz potentials, due to Guliyev \cite{Guliyev2003} for $k=1$.

\subsection{Method}
All three theorems rest on one geometric fact: a two-sided estimate for the angular measure of the set where the generalized translation stays in a ball (Lemma~\ref{lem:angular}). This estimate replaces pointwise bounds for the kernel of the generalized translation, which do not hold in the form one might expect (Remark~\ref{rem:kernel}).
\begin{itemize}
\item For the maximal operator, the two-sided estimate gives the pointwise equivalence $M_\gamma\simeq M$. This allows us to transfer the theory of variable exponent spaces on doubling metric measure spaces \cite{AdamowiczHH2015,CruzUribeCummings} to $M_\gamma$.
\item For singular integrals, the upper estimate, combined with the growth of $\mu_\gamma$, turns the size and smoothness of $K(y)=\Omega(y/|y|)|y|^{-Q}$ into Calder\'on--Zygmund estimates for the kernel $\mathcal K(x,z)=T^zK(x)$ on $X$ (Theorem~\ref{thm:CZkernel}). The $L_{2,\gamma}$-boundedness of $T_\Omega$ is proved by a Fourier--Bessel multiplier estimate, for all $k$ and all $\gamma$ (Proposition~\ref{prop:H}). Then pointwise sparse domination on spaces of homogeneous type \cite{Lorist21}, together with the weighted maximal theorem of \cite{CruzUribeCummings}, gives Theorem~\ref{thm:B}. No extrapolation is used.
\item For the fractional operators, the upper estimate gives pointwise domination by the corresponding operators on $X$, and we use the results of Cruz-Uribe and Shukla \cite{CruzUribeShukla2018}, which require the reverse doubling property (Lemma~\ref{lem:reverse}).
\end{itemize}
The method does not use any boundedness of the generalized translation $T^y$ itself on $L_{p(\cdot),\gamma}$. This is important, since already for ordinary translations, boundedness on variable exponent spaces is a strong restriction on the exponent \cite{Diening2011}.

\subsection*{Organization}
Section~\ref{sec:prelim} collects the facts on the measure, the generalized translation and variable exponent spaces. Section~\ref{sec:angular} proves the angular estimate. Section~\ref{sec:max} treats the $B$-maximal operator. Section~\ref{sec:kernel} contains the kernel estimates and the $L_{2,\gamma}$ bound for $B$-singular integrals, and Section~\ref{sec:sing} proves the weighted variable exponent bounds for them. Section~\ref{sec:frac} treats the fractional operators. Section~\ref{sec:remarks} contains concluding remarks.

\section{Preliminaries}\label{sec:prelim}

\subsection{Notation, balls and the measure}
We write $x=(x',x'')$ with $x'=(x_1,\dots,x_k)$ and $x''=(x_{k+1},\dots,x_n)$. For $x\in\Rk$ and $r>0$ let
\[
B(x,r)=\{y\in\Rk:\ |x-y|<r\},\qquad |E|_\gamma=\mu_\gamma(E).
\]
All balls in this paper are balls of the metric space $(\Rk,|\cdot|)$, i.e.\ Euclidean balls intersected with $\Rk$; they may touch the boundary hyperplanes $\{x_i=0\}$. We also write $B(0,r)=\{y\in\Rk:|y|<r\}$, although $0\notin\Rk$. We write $A\lesssim B$ if $A\le CB$ with $C$ depending only on $n$, $k$ and $\gamma$ (and on $\Omega$ in Sections~\ref{sec:kernel}--\ref{sec:sing}), and $A\simeq B$ if $A\lesssim B\lesssim A$.

\begin{lemma}\label{lem:ballmeasure}
For $x\in\Rk$ and $r>0$,
\[
|B(x,r)|_\gamma\simeq r^n\prod_{i=1}^k(x_i+r)^{\gamma_i},\qquad |B(0,r)|_\gamma=\omega_{n,k,\gamma}\,r^Q ,
\]
where $\omega_{n,k,\gamma}=|B(0,1)|_\gamma$. In particular, $\mu_\gamma$ is doubling: there is $C_\mu$ with $|B(x,2r)|_\gamma\le C_\mu|B(x,r)|_\gamma$ for all $x\in\Rk$ and $r>0$. Thus $X=(\Rk,|\cdot|,\mu_\gamma)$ is a space of homogeneous type in the sense of Coifman and Weiss \cite{CoifmanWeiss1971}.
\end{lemma}

\begin{proof}
For $t\ge0$, $\rho>0$ and $g>0$ we have
\begin{align*}
&\int_{\max(0,t-\rho)}^{t+\rho}s^{g}\,ds\le2\rho\,(t+\rho)^{g},\\
&\int_t^{t+\rho}s^{g}\,ds\ge\int_{t+\rho/2}^{t+\rho}s^{g}\,ds\ge\frac\rho2\Big(t+\frac\rho2\Big)^{g}\ge\frac\rho{2^{1+g}}(t+\rho)^{g}.
\end{align*}
The ball $B(x,r)$ is contained in the box $\prod_{i\le k}[\max(0,x_i-r),x_i+r]\times\prod_{j>k}[x_j-r,x_j+r]$, and it contains the box $\prod_{j\le n}[x_j,x_j+r/(2\sqrt n)]$. Since $\mu_\gamma$ is a product measure, the two estimates above give the first claim. The second follows from the homogeneity $\mu_\gamma(\lambda E)=\lambda^Q\mu_\gamma(E)$.
\end{proof}

In polar coordinates $y=r\theta$, $r>0$, $\theta\in S_+$, we have $d\mu_\gamma(y)=r^{Q-1}\theta^\gamma\,dr\,d\sigma(\theta)$, where $\theta^\gamma=\theta_1^{\gamma_1}\cdots\theta_k^{\gamma_k}$ and $\sigma$ is surface measure on $S^{n-1}$; thus $\omega_{n,k,\gamma}=Q^{-1}\int_{S_+}\theta^\gamma\,d\sigma(\theta)$.

\begin{lemma}\label{lem:reverse}
The measure $\mu_\gamma$ has the following properties.
\begin{enumerate}
\item[(i)] Lower mass bound: $|B(x,r)|_\gamma\ge c\,r^Q$ for all $x\in\Rk$ and $r>0$.
\item[(ii)] Growth: $|B(x,R)|_\gamma\ge c\,(R/r)^n\,|B(x,r)|_\gamma$ for $0<r\le R$.
\item[(iii)] Reverse doubling: there is $\theta_0\in(0,1)$ such that $|B(x,r/2)|_\gamma\le\theta_0\,|B(x,r)|_\gamma$ for all $x$ and $r>0$.
\end{enumerate}
\end{lemma}

\begin{proof}
(i) and (ii) follow from Lemma~\ref{lem:ballmeasure}, since $x_i+r\ge r$ and $x_i+R\ge x_i+r$. For (iii), let $e_1$ be the first coordinate vector and $x^*=x+\frac34re_1\in\Rk$. Then $B(x^*,r/8)\subset B(x,r)\setminus B(x,r/2)$ and $B(x,r)\subset B(x^*,2r)$. By doubling,
\[
|B(x^*,r/8)|_\gamma\ge C_\mu^{-4}|B(x^*,2r)|_\gamma\ge C_\mu^{-4}|B(x,r)|_\gamma ,
\]
and hence $|B(x,r/2)|_\gamma\le(1-C_\mu^{-4})|B(x,r)|_\gamma$.
\end{proof}

\subsection{The generalized translation}
For $g>0$ let $\nu_g$ be the probability measure $d\nu_g(\alpha)=c_g\sin^{g-1}\alpha\,d\alpha$ on $[0,\pi]$, with $c_g=\Gamma(\frac{g+1}2)/(\sqrt\pi\,\Gamma(\frac g2))$, and put $\nu_\gamma=\nu_{\gamma_1}\otimes\dots\otimes\nu_{\gamma_k}$ on $[0,\pi]^k$. For $s,t\ge0$ and $\alpha\in[0,\pi]$ write $(s,t)_\alpha=(s^2+t^2-2st\cos\alpha)^{1/2}$, and for $x,y\in\Rk$ and $\alpha\in[0,\pi]^k$ put
\[
z^\alpha(x,y)=\big((x_1,y_1)_{\alpha_1},\dots,(x_k,y_k)_{\alpha_k},\,x''-y''\big)\in\overline{\Rk} .
\]
The generalized translation associated with $\Delta_B$ is \cite{Levitan1951,Kipriyanov1997}
\begin{equation}\label{eq:Ty}
T^yf(x)=\int_{[0,\pi]^k}f\big(z^\alpha(x,y)\big)\,d\nu_\gamma(\alpha),\qquad x,y\in\Rk,
\end{equation}
for measurable $f\ge0$ or $f$ such that the integral converges absolutely. It is the ordinary translation in $x''$ composed with the one-dimensional Bessel translations in $x_1,\dots,x_k$. Clearly $T^y$ is positive, $|T^yf|\le T^y|f|$, and $T^y1=1$.

Note that $(s,t)_\alpha$ is the distance between the points $s$ and $te^{i\alpha}$ of the complex plane. Hence the triangle inequality gives $(s,t)_\alpha\ge|s-t|$, $|(s,t)_\alpha-(\tilde s,t)_\alpha|\le|s-\tilde s|$ and $|(s,t)_\alpha-s|\le t$. Consequently,
\begin{equation}\label{eq:lip}
|z^\alpha(x,y)|\ge|x-y|,\qquad\big|z^\alpha(x,y)-z^\alpha(\tilde x,y)\big|\le|x-\tilde x|,\qquad\big|z^\alpha(x,y)-x\big|\le|y| .
\end{equation}
Moreover, $(s,t)_\alpha=(t,s)_\alpha$, so $|z^\alpha(x,y)|=|z^\alpha(y,x)|$, and $z^\alpha(y,\cdot)$ is $1$-Lipschitz as well.

For $x,y,z>0$ let $\mathcal A(x,y,z)$ be the area of the triangle with side lengths $x,y,z$ when such a triangle exists, i.e.\ when $|x-y|<z<x+y$:
\[
\mathcal A(x,y,z)=\tfrac14\sqrt{(x+y+z)(-x+y+z)(x-y+z)(x+y-z)} .
\]

\begin{lemma}[Kernel of the one-dimensional translation]\label{lem:kernel}
Let $g>0$. For $x,y>0$ and measurable $f\ge0$ on $(0,\infty)$,
\begin{align*}
&\int_0^\pi f\big((x,y)_\alpha\big)\,d\nu_g(\alpha)=\int_0^\infty f(z)\,K_g(x,y,z)\,z^g\,dz,\\
&K_g(x,y,z)=\frac{c_g\,2^{g-2}\,\mathcal A(x,y,z)^{g-2}}{(xyz)^{g-1}}\,\mathbf 1_{(|x-y|,\,x+y)}(z).
\end{align*}
The kernel $K_g$ is nonnegative, symmetric in $(x,y,z)$, and $\int_0^\infty K_g(x,y,z)\,z^g\,dz=1$.
\end{lemma}

\begin{proof}
Substitute $z=(x,y)_\alpha$, which is increasing in $\alpha\in(0,\pi)$ and maps $(0,\pi)$ onto $(|x-y|,x+y)$. Then $z\,dz=xy\sin\alpha\,d\alpha$ and $\sin\alpha=2\mathcal A(x,y,z)/(xy)$. Hence
\[
d\nu_g(\alpha)=c_g\sin^{g-2}\alpha\,\frac{z\,dz}{xy}=c_g\Big(\frac{2\mathcal A}{xy}\Big)^{g-2}\frac{z^{1-g}}{xy}\,z^g\,dz=\frac{c_g2^{g-2}\mathcal A^{g-2}}{(xyz)^{g-1}}\,z^g\,dz .
\]
Symmetry follows because $\mathcal A$ is symmetric. The total mass is $\nu_g([0,\pi])=1$.
\end{proof}

\begin{remark}\label{rem:kernel}
With respect to $dz$, the translation has the density $k_g(x,y,z)=K_g(x,y,z)z^g=c_g\,\frac{z}{xy}\sin^{g-2}\alpha$, $z=(x,y)_\alpha$. No estimate of the form $k_g(x,y,z)\lesssim(xy)^{-1/2}$ can hold, for any $g>0$. Indeed, $k_g(x,y,\cdot)$ has total mass $1$ on an interval of length $2\min(x,y)$, so $\sup_zk_g(x,y,z)\ge1/(2y)$ when $y\le x$, and $1/(2y)\gg(xy)^{-1/2}$ when $y\ll x$. Moreover, for $0<g<2$ and fixed $x,y$, $k_g(x,y,\cdot)$ is unbounded near the endpoints $z=|x-y|$ and $z=x+y$. Instead of pointwise bounds for the kernel, we use the angular estimate of Lemma~\ref{lem:angular}.
\end{remark}

The following identity is the commutativity of the generalized convolution \cite{Levitan1951,Kipriyanov1997}; we include the short proof.

\begin{lemma}[Commutativity]\label{lem:commute}
Let $f,h$ be measurable on $\Rk$ and $x\in\Rk$. If $f,h\ge0$, or if $\int|h(y)|\,T^y|f|(x)\,d\mu_\gamma(y)<\infty$, then
\[
\int_{\Rk}h(y)\,T^yf(x)\,d\mu_\gamma(y)=\int_{\Rk}f(z)\,T^zh(x)\,d\mu_\gamma(z).
\]
In particular, $\int T^yf(x)\,d\mu_\gamma(y)=\int f\,d\mu_\gamma$ for $f\ge0$.
\end{lemma}

\begin{proof}
By Lemma~\ref{lem:kernel} in each Bessel variable,
\[
T^yf(x)=\int f\big(z',x''-y''\big)\prod_{i=1}^kK_{\gamma_i}(x_i,y_i,z_i)\,(z')^\gamma dz' .
\]
Insert this into the left-hand side, substitute $z''=x''-y''$ in the Euclidean variables, and use Tonelli's (or Fubini's) theorem. Since $K_{\gamma_i}(x_i,y_i,z_i)=K_{\gamma_i}(x_i,z_i,y_i)$, the inner integral in $y$ equals $T^zh(x)$. The last claim is the case $h=1$.
\end{proof}

Consequently $T^yf(x)$ depends only on the $\mu_\gamma$-a.e.\ class of $f$, and, by Jensen's inequality and Lemma~\ref{lem:commute} applied to $|f|^p$, $\|T^yf\|_{p,\gamma}\le\|f\|_{p,\gamma}$ for $1\le p<\infty$.

\subsection{Variable exponent Lebesgue spaces and weights}\label{sec:varexp}
Let $\mathcal P$ be the set of measurable functions $p:\Rk\to[1,\infty]$, and put
\[
p^-=\operatorname*{ess\,inf}p,\qquad p^+=\operatorname*{ess\,sup}p,\qquad\Omega_\infty=\{x:p(x)=\infty\}.
\]
For measurable $f$ the modular is
\[
\varrho_{p(\cdot),\gamma}(f)=\int_{\Rk\setminus\Omega_\infty}|f(x)|^{p(x)}\,d\mu_\gamma(x)+\operatorname*{ess\,sup}_{\Omega_\infty}|f| ,
\]
and $L_{p(\cdot),\gamma}$ is the space of those $f$ with $\varrho_{p(\cdot),\gamma}(f/\lambda)<\infty$ for some $\lambda>0$, with the Luxemburg norm
\[
\|f\|_{p(\cdot),\gamma}=\inf\{\lambda>0:\varrho_{p(\cdot),\gamma}(f/\lambda)\le1\}.
\]
This is a Banach space, and $\varrho_{p(\cdot),\gamma}(f)\le1$ if and only if $\|f\|_{p(\cdot),\gamma}\le1$ \cite[Ch.~3]{Diening2011}. If $p$ is constant, $L_{p(\cdot),\gamma}$ is the weighted space $L_{p,\gamma}=L^p(\Rk,\mu_\gamma)$. Let $p'$ be defined by $1/p+1/p'=1$. We use H\"older's inequality $\int|fg|\,d\mu_\gamma\le2\|f\|_{p(\cdot),\gamma}\|g\|_{p'(\cdot),\gamma}$ and the norm conjugate formula
\begin{equation}\label{eq:dual}
\|f\|_{p(\cdot),\gamma}\le2\sup\Big\{\int|fh|\,d\mu_\gamma:\ \|h\|_{p'(\cdot),\gamma}\le1\Big\},
\end{equation}
valid for every measurable $f$ \cite[Corollary~3.2.14]{Diening2011}.

\begin{definition}[Log-H\"older continuity \cite{Diening2011,CruzUribeFiorenza2013}]
A function $\beta:\Rk\to\mathbb{R}$ is \emph{locally log-H\"older continuous} if there is $c_1>0$ such that
\[
|\beta(x)-\beta(y)|\le\frac{c_1}{\log(e+1/|x-y|)}\qquad\text{for a.e. }x,y\in\Rk,
\]
and satisfies the \emph{log-H\"older decay condition} if there are $\beta_\infty\in\mathbb{R}$ and $c_2>0$ such that
\[
|\beta(x)-\beta_\infty|\le\frac{c_2}{\log(e+|x|)}\qquad\text{for a.e. }x\in\Rk.
\]
We write $p\in\mathcal P^{\log}$ if $p\in\mathcal P$ and $1/p$ satisfies both conditions (with $1/p_\infty:=\beta_\infty$).
\end{definition}

The decay condition is taken with respect to the point $0\in\partial\Rk$. Since $\log(e+|x|)\simeq\log(e+|x-x_0|)$ for any fixed $x_0$, replacing $0$ by a base point $x_0\in\Rk$, as in \cite{AdamowiczHH2015,CruzUribeCummings,CruzUribeShukla2018}, gives an equivalent condition. If $p\in\mathcal P^{\log}$, then $p'\in\mathcal P^{\log}$, since $1/p'=1-1/p$.

\begin{lemma}\label{lem:p1p}
Let $p\in\mathcal P$ with $1\le p^-\le p^+<\infty$. Then for a.e.\ $x,y$,
\[
\frac{|p(x)-p(y)|}{(p^+)^2}\le\Big|\frac1{p(x)}-\frac1{p(y)}\Big|\le\frac{|p(x)-p(y)|}{(p^-)^2}.
\]
Consequently, $p$ satisfies the local log-H\"older condition (resp.\ the decay condition with limit $p_\infty\in[p^-,p^+]$) if and only if $1/p$ does.
\end{lemma}

\begin{proof}
This follows from $\frac1{p(x)}-\frac1{p(y)}=\frac{p(y)-p(x)}{p(x)p(y)}$ and $(p^-)^2\le p(x)p(y)\le(p^+)^2$. For the decay condition apply the same identity with $p(y)$ replaced by $p_\infty$; the decay condition for $1/p$ forces $1/p_\infty\in[1/p^+,1/p^-]$.
\end{proof}

A \emph{weight} is a locally $\mu_\gamma$-integrable function $w$ with $0<w<\infty$ a.e. For $p\in\mathcal P$ with $1<p^-\le p^+<\infty$, the weighted space $L_{p(\cdot),\gamma}(w)$ consists of those $f$ with $fw\in L_{p(\cdot),\gamma}$, normed by $\|fw\|_{p(\cdot),\gamma}$.

\begin{definition}[\cite{CruzUribeFN2012,CruzUribeCummings}]\label{def:Ap}
Let $1<p^-\le p^+<\infty$. A weight $w$ belongs to $A_{p(\cdot)}(\mu_\gamma)$ if $w^{-1}$ is locally integrable and there is $K>0$ such that
\[
\|w\chi_B\|_{p(\cdot),\gamma}\,\|w^{-1}\chi_B\|_{p'(\cdot),\gamma}\le K\,|B|_\gamma\qquad\text{for all balls }B .
\]
\end{definition}

The definition is symmetric: $w\in A_{p(\cdot)}(\mu_\gamma)$ if and only if $w^{-1}\in A_{p'(\cdot)}(\mu_\gamma)$. If $p$ is constant and $w=v^{1/p}$, then
\[
\|w\chi_B\|_{p,\gamma}\|w^{-1}\chi_B\|_{p',\gamma}=\Big(\int_Bv\,d\mu_\gamma\Big)^{1/p}\Big(\int_Bv^{-p'/p}\,d\mu_\gamma\Big)^{1/p'},
\]
so $w\in A_{p(\cdot)}(\mu_\gamma)$ means that $v=w^p$ belongs to the Muckenhoupt class $A_p(\mu_\gamma)$ of $X$:
\[
[v]_{A_p(\mu_\gamma)}=\sup_B\Big(\frac1{|B|_\gamma}\int_Bv\,d\mu_\gamma\Big)\Big(\frac1{|B|_\gamma}\int_Bv^{-p'/p}\,d\mu_\gamma\Big)^{p/p'}<\infty .
\]

Let
\[
\widetilde Mf(x)=\sup_{B\ni x}\frac1{|B|_\gamma}\int_B|f|\,d\mu_\gamma
\]
be the (non-centred) Hardy--Littlewood maximal operator of $X$, the supremum being taken over all balls containing $x$. We use the following two results.

\begin{theorem}[Adamowicz, Harjulehto and H\"ast\"o \cite{AdamowiczHH2015}]\label{thm:AHH}
Let $p\in\mathcal P^{\log}$ with $p^->1$. Then $\|\widetilde Mf\|_{p(\cdot),\gamma}\le C\,\frac{p^-}{p^--1}\|f\|_{p(\cdot),\gamma}$.
\end{theorem}

\begin{theorem}[Cruz-Uribe and Cummings \cite{CruzUribeCummings}]\label{thm:CC}
Let $p\in\mathcal P^{\log}$ with $1<p^-\le p^+<\infty$, and let $w$ be a weight. Then $\|(\widetilde Mf)w\|_{p(\cdot),\gamma}\le C\|fw\|_{p(\cdot),\gamma}$ for all $f$ if and only if $w\in A_{p(\cdot)}(\mu_\gamma)$.
\end{theorem}

Theorem~\ref{thm:AHH} is \cite[Corollary 1.8]{AdamowiczHH2015}: by Lemma~\ref{lem:ballmeasure}, $\mu_\gamma$ is doubling and $0<\mu_\gamma(B)<\infty$ for every ball, and, with the base point $x_0=(1,\dots,1,0,\dots,0)\in\Rk$, our conditions on $1/p$ are those of \cite[Definition 1.2]{AdamowiczHH2015}, so $p\in\mathcal P^{\log}_d(X)$ in the notation there. In Theorem~\ref{thm:CC}, $X$ is a space of homogeneous type and $\mu_\gamma$ is a Radon measure; by Lemma~\ref{lem:p1p}, $p$ belongs to the class $LH$ of \cite{CruzUribeCummings}, whose local condition is required only for $|x-y|<1/2$ and whose decay condition uses a base point.

\section{An angular estimate for the generalized translation}\label{sec:angular}

\begin{lemma}\label{lem:angular1}
Let $g>0$. There is $C_g$ such that for all $s,t>0$ and $r>0$,
\[
\nu_g\{\alpha\in[0,\pi]:(s,t)_\alpha<r\}\le C_g\Big(\frac r{s+r}\Big)^{g},
\]
and the left-hand side vanishes if $|s-t|\ge r$.
\end{lemma}

\begin{proof}
Since $(s,t)_\alpha\ge|s-t|$, the set is empty if $|s-t|\ge r$. If $s\le2r$, the bound holds with $C_g=3^g$, because $\nu_g$ is a probability measure and $r/(s+r)\ge1/3$. Let $s>2r$ and $|s-t|<r$; then $t>s/2$. Since $1-\cos\alpha\ge2\alpha^2/\pi^2$ on $[0,\pi]$,
\[
(s,t)_\alpha^2=(s-t)^2+2st(1-\cos\alpha)\ge\frac{4st}{\pi^2}\alpha^2\ge\frac{2s^2}{\pi^2}\alpha^2 .
\]
Hence $(s,t)_\alpha<r$ implies $\alpha<\alpha_0:=\pi r/(\sqrt2\,s)$. Since $\sin\alpha\le\alpha$,
\[
\nu_g([0,\alpha_0])\le c_g\int_0^{\alpha_0}\alpha^{g-1}d\alpha=\frac{c_g}g\alpha_0^g\le C_g\Big(\frac rs\Big)^g\le C_g2^g\Big(\frac r{s+r}\Big)^g .\qedhere
\]
\end{proof}

\begin{lemma}[Angular estimate]\label{lem:angular}
For $r>0$ let $\chi_r$ be the characteristic function of $B(0,r)$. Then for all $x,y\in\Rk$,
\[
c\,\frac{r^Q}{|B(x,r)|_\gamma}\,\mathbf 1_{B(x,r/2)}(y)\le T^y\chi_r(x)=\nu_\gamma\big\{\alpha:|z^\alpha(x,y)|<r\big\}\le C\,\frac{r^Q}{|B(x,r)|_\gamma}\,\mathbf 1_{B(x,r)}(y),
\]
with $c,C>0$ depending only on $n$, $k$ and $\gamma$.
\end{lemma}

\begin{proof}
For $\nu_\gamma$-a.e.\ $\alpha$ the point $z^\alpha(x,y)$ lies in $\Rk$. By \eqref{eq:Ty}, $T^y\chi_r(x)$ is the $\nu_\gamma$-measure of the set of $\alpha$ with
\[
\sum_{i=1}^k(x_i,y_i)_{\alpha_i}^2+|x''-y''|^2<r^2 .
\]
This set is empty unless $|x-y|<r$, by \eqref{eq:lip}. It is contained in the product of the sets $\{\alpha_i:(x_i,y_i)_{\alpha_i}<r\}$. By independence and Lemma~\ref{lem:angular1},
\[
T^y\chi_r(x)\le\mathbf 1_{B(x,r)}(y)\prod_{i=1}^kC_{\gamma_i}\Big(\frac r{x_i+r}\Big)^{\gamma_i}.
\]
By Lemma~\ref{lem:ballmeasure}, $\prod_i(r/(x_i+r))^{\gamma_i}\simeq r^Q/|B(x,r)|_\gamma$. This proves the upper bound.

For the lower bound, let $|x-y|<r/2$. Since $(x_i,y_i)_{\alpha_i}^2=(x_i-y_i)^2+2x_iy_i(1-\cos\alpha_i)\le(x_i-y_i)^2+x_iy_i\alpha_i^2$,
\[
\sum_{i=1}^k(x_i,y_i)_{\alpha_i}^2+|x''-y''|^2\le|x-y|^2+\sum_{i=1}^kx_iy_i\alpha_i^2<\frac{r^2}4+\sum_{i=1}^kx_iy_i\alpha_i^2 .
\]
This is $<r^2$ if $\alpha_i\le b_i:=\frac{\sqrt3\,r}{2\sqrt{k\,x_iy_i}}$ for every $i$. Since $y_i<x_i+r/2$, we have $\sqrt{x_iy_i}\le x_i+r$, so $b_i\ge\frac{\sqrt3}{2\sqrt k}\frac r{x_i+r}$. For $g>0$ and $0<b\le\pi/2$, we have $\nu_g([0,b])\ge c'_gb^g$: for $g\ge1$ use $\sin\alpha\ge2\alpha/\pi$, and for $g<1$ use $\sin^{g-1}\alpha\ge\alpha^{g-1}$. Since $r/(x_i+r)\le1$, we have $\min(b_i,\pi/2)\ge\min\big(\tfrac{\sqrt3}{2\sqrt k},\tfrac\pi2\big)\frac r{x_i+r}$. By independence,
\[
T^y\chi_r(x)\ge\prod_{i=1}^k\nu_{\gamma_i}\big([0,\min(b_i,\pi/2)]\big)\ge c\prod_{i=1}^k\Big(\frac r{x_i+r}\Big)^{\gamma_i}\simeq\frac{r^Q}{|B(x,r)|_\gamma} .\qedhere
\]
\end{proof}

\section{The \texorpdfstring{$B$}{B}-maximal operator}\label{sec:max}

\begin{definition}\label{def:Bmax}
We write $f\in L^1_{\rm loc}(\Rk,\mu_\gamma)$ if $\int_B|f|\,d\mu_\gamma<\infty$ for every ball $B$ of $\Rk$. For every measurable $f$, the $B$-maximal operator is defined, with values in $[0,\infty]$, by
\[
M_\gamma f(x)=\sup_{r>0}\frac1{|B(0,r)|_\gamma}\int_{B(0,r)}T^y|f|(x)\,d\mu_\gamma(y),\qquad x\in\Rk.
\]
The centred Hardy--Littlewood maximal operator of $X$ is
\[
Mf(x)=\sup_{r>0}\frac1{|B(x,r)|_\gamma}\int_{B(x,r)}|f(z)|\,d\mu_\gamma(z).
\]
\end{definition}

For $k=1$ this is the $B$-maximal function of \cite{Guliyev2003}. The set $B(0,r)$ is not a ball of the metric space $\Rk$; it is the natural set of translation parameters, and the average of $T^y|f|(x)$ over $y\in B(0,r)$ is the generalized analogue of the average of $|f|$ over the ball $x-B(0,r)$. The function $M_\gamma f$ is measurable: by Lemma~\ref{lem:commute},
\[
\int_{B(0,r)}T^y|f|(x)\,d\mu_\gamma(y)=\int|f(z)|\,T^z\chi_r(x)\,d\mu_\gamma(z)
\]
is a measurable function of $x$, and it is left-continuous and nondecreasing in $r$, so the supremum may be taken over rational $r$.

\begin{theorem}\label{thm:pointwise}
There are constants $c,C>0$, depending only on $n$, $k$ and $\gamma$, such that
\[
c\,Mf(x)\le M_\gamma f(x)\le C\,Mf(x)\qquad\text{for all }x\in\Rk\text{ and all measurable }f ,
\]
with the convention that both sides may be $+\infty$.
\end{theorem}

\begin{proof}
Fix $x$ and $r>0$. By Lemma~\ref{lem:commute} and Lemma~\ref{lem:angular},
\begin{equation}\label{eq:keyavg}
\int_{B(0,r)}T^y|f|(x)\,d\mu_\gamma(y)=\int|f(z)|\,T^z\chi_r(x)\,d\mu_\gamma(z)\le C\frac{r^Q}{|B(x,r)|_\gamma}\int_{B(x,r)}|f(z)|\,d\mu_\gamma(z).
\end{equation}
Divide by $|B(0,r)|_\gamma=\omega_{n,k,\gamma}r^Q$ and take the supremum over $r$; this gives the upper bound. By the lower bound in Lemma~\ref{lem:angular} and doubling,
\begin{align*}
\frac1{|B(0,r)|_\gamma}\int_{B(0,r)}T^y|f|(x)\,d\mu_\gamma(y)&\ge\frac{c}{|B(x,r)|_\gamma}\int_{B(x,r/2)}|f|\,d\mu_\gamma\\
&\ge\frac{c}{C_\mu}\cdot\frac1{|B(x,r/2)|_\gamma}\int_{B(x,r/2)}|f|\,d\mu_\gamma .
\end{align*}
Taking the supremum over $r$ gives the lower bound.
\end{proof}

\begin{remark}\label{rem:centred}
The centred operator $M$ is comparable to $\widetilde M$: clearly $Mf\le\widetilde Mf$, and $\widetilde Mf\le C_\mu^2Mf$, because a ball $B=B(c,r)\ni x$ is contained in $B(x,2r)$, and $B(x,2r)\subset B(c,3r)\subset B(c,4r)$ gives $|B(x,2r)|_\gamma\le C_\mu^2|B|_\gamma$. Hence, for any Banach function norm, a norm inequality for $M_\gamma$ is equivalent, up to constants, to the same inequality for $\widetilde M$.
\end{remark}

\begin{cor}\label{cor:constant}
$M_\gamma$ is of weak type $(1,1)$ with respect to $\mu_\gamma$, and bounded on $L_{p,\gamma}$ for $1<p\le\infty$.
\end{cor}

\begin{proof}
On spaces of homogeneous type $\widetilde M$ is of weak type $(1,1)$ and bounded on $L^p$, $1<p\le\infty$ \cite{CoifmanWeiss1971}. Apply Theorem~\ref{thm:pointwise} and Remark~\ref{rem:centred}.
\end{proof}

\begin{theorem}\label{thm:maxvar}
Let $p\in\mathcal P^{\log}$ with $p^->1$. Then there is a constant $C$, depending on $n$, $k$, $\gamma$ and the log-H\"older constants of $1/p$, such that
\[
\|M_\gamma f\|_{p(\cdot),\gamma}\le C\,\frac{p^-}{p^--1}\,\|f\|_{p(\cdot),\gamma}\qquad\text{for all }f\in L_{p(\cdot),\gamma}.
\]
\end{theorem}

\begin{proof}
By Theorem~\ref{thm:pointwise}, $M_\gamma f\le CMf\le C\widetilde Mf$. Apply Theorem~\ref{thm:AHH} and the monotonicity of the Luxemburg norm.
\end{proof}

\begin{remark}
Theorem~\ref{thm:maxvar} allows unbounded exponents, $p^+=\infty$. For $p^+<\infty$, Lemma~\ref{lem:p1p} shows that the hypothesis may equivalently be imposed on $p$ instead of $1/p$.
\end{remark}

\begin{theorem}\label{thm:weighted}
Let $p\in\mathcal P^{\log}$ with $1<p^-\le p^+<\infty$. Then the following are equivalent for a weight $w$:
\begin{enumerate}
\item[(a)] there is $C$ such that $\|(M_\gamma f)\,w\|_{p(\cdot),\gamma}\le C\,\|f\,w\|_{p(\cdot),\gamma}$ for all $f\in L_{p(\cdot),\gamma}(w)$;
\item[(b)] $w\in A_{p(\cdot)}(\mu_\gamma)$.
\end{enumerate}
In (a), $C$ depends only on $n$, $k$, $\gamma$, the log-H\"older constants of $p$, $p^\pm$ and the $A_{p(\cdot)}$ constant of $w$.
\end{theorem}

\begin{proof}
Since $M_\gamma f$ and $Mf$ are defined in $[0,\infty]$ for every measurable $f$ and Theorem~\ref{thm:pointwise} holds for all such $f$, statement (a) is meaningful for every $f$ with $fw\in L_{p(\cdot),\gamma}$. By Theorem~\ref{thm:pointwise} and Remark~\ref{rem:centred},
\[
c\,(\widetilde Mf)w\le(M_\gamma f)w\le C(\widetilde Mf)w .
\]
Hence (a) holds if and only if $\widetilde M$ is bounded on $L_{p(\cdot),\gamma}(w)$, which by Theorem~\ref{thm:CC} is equivalent to (b).
\end{proof}

For constant exponents, Theorem~\ref{thm:weighted} says that $M_\gamma$ is bounded on $L_p(v\,d\mu_\gamma)$, $1<p<\infty$, if and only if $v\in A_p(\mu_\gamma)$.

\section{\texorpdfstring{$B$}{B}-singular integrals: the kernel and the \texorpdfstring{$L_{2,\gamma}$}{L2} bound}\label{sec:kernel}

Throughout Sections~\ref{sec:kernel} and~\ref{sec:sing}, $\Omega:S_+\to\mathbb{C}$ is Lipschitz,
\[
|\Omega(\theta)-\Omega(\theta')|\le L\,|\theta-\theta'|,\qquad\theta,\theta'\in S_+ ,
\]
and satisfies the cancellation condition
\begin{equation}\label{eq:cancel}
\int_{S_+}\Omega(\theta)\,\theta^\gamma\,d\sigma(\theta)=0 .
\end{equation}
Put $K(y)=\Omega(y/|y|)\,|y|^{-Q}$ for $y\in\overline{\Rk}\setminus\{0\}$. Then $|K(y)|\le\|\Omega\|_\infty|y|^{-Q}$, and
\begin{equation}\label{eq:Ksmooth}
|K(y)-K(\tilde y)|\le C_\Omega\,\frac{|y-\tilde y|}{|y|^{Q+1}}\qquad\text{if }|y-\tilde y|\le\tfrac12|y| ,
\end{equation}
with $C_\Omega$ depending only on $\|\Omega\|_\infty$, $L$ and $Q$. By polar coordinates, \eqref{eq:cancel} is equivalent to $\int_{\{a<|y|<b\}}K\,d\mu_\gamma=0$ for all $0<a<b$. The $B$-singular integral is
\[
T_\Omega f(x)=\lim_{\varepsilon\to0}\int_{\{|y|>\varepsilon\}}T^yf(x)\,K(y)\,d\mu_\gamma(y).
\]

\subsection{The Calder\'on--Zygmund kernel}

\begin{theorem}\label{thm:CZkernel}
For $x\ne y$ let
\[
\mathcal K(x,y)=T^yK(x)=\int_{[0,\pi]^k}K\big(z^\alpha(x,y)\big)\,d\nu_\gamma(\alpha),\qquad V(x,y)=|B(x,|x-y|)|_\gamma .
\]
Then $V(x,y)\simeq V(y,x)$, and
\begin{align}
&|\mathcal K(x,y)|\le\frac C{V(x,y)},\label{eq:size}\\
&|\mathcal K(x,y)-\mathcal K(\tilde x,y)|+|\mathcal K(y,x)-\mathcal K(y,\tilde x)|\le C\,\frac{|x-\tilde x|}{|x-y|}\,\frac1{V(x,y)}\qquad\text{if }|x-\tilde x|\le\tfrac12|x-y| .\label{eq:smooth}
\end{align}
\end{theorem}

\begin{proof}
Fix $x\ne y$ and put $d=|x-y|$. Since $B(x,d)\subset B(y,2d)$ and $B(y,d)\subset B(x,2d)$, doubling gives $V(x,y)\simeq V(y,x)$.

For $j\ge0$ let $E_j=\{\alpha:2^jd\le|z^\alpha(x,y)|<2^{j+1}d\}$. By \eqref{eq:lip}, $[0,\pi]^k=\bigcup_jE_j$. By Lemma~\ref{lem:angular}, $\nu_\gamma(E_j)\le C(2^{j+1}d)^Q/|B(x,2^{j+1}d)|_\gamma$. Hence, for $\beta\ge0$, by Lemma~\ref{lem:reverse}(ii),
\begin{equation}\label{eq:dyadic}
\int\frac{d\nu_\gamma(\alpha)}{|z^\alpha(x,y)|^{Q+\beta}}\le C\sum_{j\ge0}\frac{(2^jd)^{-\beta}}{|B(x,2^{j+1}d)|_\gamma}\le\frac{C\,d^{-\beta}}{V(x,y)}\sum_{j\ge0}2^{-j(\beta+n)}\le\frac{C\,d^{-\beta}}{V(x,y)} .
\end{equation}
With $\beta=0$ this gives \eqref{eq:size}.

Let $|x-\tilde x|\le d/2$. By \eqref{eq:lip}, $|z^\alpha(x,y)-z^\alpha(\tilde x,y)|\le|x-\tilde x|\le\frac12|z^\alpha(x,y)|$ for every $\alpha$. By \eqref{eq:Ksmooth} and \eqref{eq:dyadic} with $\beta=1$,
\[
|\mathcal K(x,y)-\mathcal K(\tilde x,y)|\le C_\Omega|x-\tilde x|\int\frac{d\nu_\gamma(\alpha)}{|z^\alpha(x,y)|^{Q+1}}\le C\,\frac{|x-\tilde x|}{d\,V(x,y)} .
\]
For the second term, $\mathcal K(y,x)=\int K(z^\alpha(y,x))\,d\nu_\gamma(\alpha)$. We have $|z^\alpha(y,x)|=|z^\alpha(x,y)|$ and $|z^\alpha(y,x)-z^\alpha(y,\tilde x)|\le|x-\tilde x|$, so the same argument applies, with the same sets $E_j$.
\end{proof}

Let $\mathcal D$ be the class of Lipschitz functions on $\Rk$ with bounded support.

\begin{lemma}\label{lem:pv}
Let $f\in\mathcal D$. Then for every $x\in\Rk$ the limit $T_\Omega f(x)$ exists and
\begin{equation}\label{eq:pvformula}
T_\Omega f(x)=\int_{B(0,1)}\big(T^yf(x)-f(x)\big)K(y)\,d\mu_\gamma(y)+\int_{\Rk\setminus B(0,1)}T^yf(x)\,K(y)\,d\mu_\gamma(y),
\end{equation}
both integrals converging absolutely. Moreover, if $x\notin\operatorname{supp}f$, then
\begin{equation}\label{eq:repr}
T_\Omega f(x)=\int_{\Rk}\mathcal K(x,z)\,f(z)\,d\mu_\gamma(z),
\end{equation}
with an absolutely convergent integral.
\end{lemma}

\begin{proof}
By \eqref{eq:cancel}, $\int_{\{\varepsilon<|y|<1\}}K\,d\mu_\gamma=0$. By \eqref{eq:lip}, $|T^yf(x)-f(x)|\le\|f\|_{\mathrm{Lip}}|y|$. Moreover $\int_{B(0,1)}|y|^{1-Q}\,d\mu_\gamma(y)<\infty$, since $|B(0,r)|_\gamma=\omega_{n,k,\gamma}r^Q$. This gives the first integral, by dominated convergence. The second converges absolutely, because $|K(y)|\le\|\Omega\|_\infty$ for $|y|\ge1$ and $\int T^y|f|(x)\,d\mu_\gamma(y)=\|f\|_{1,\gamma}$ by Lemma~\ref{lem:commute}.

Let $x\notin\operatorname{supp}f$ and $\delta=\operatorname{dist}(x,\operatorname{supp}f)>0$. By \eqref{eq:lip}, $T^yf(x)=0$ for $|y|<\delta$. Hence $T_\Omega f(x)=\int h(y)T^yf(x)\,d\mu_\gamma(y)$ with $h=K\mathbf 1_{\{|y|\ge\delta\}}$, an absolutely convergent integral. By Lemma~\ref{lem:commute}, it equals $\int f(z)\,T^zh(x)\,d\mu_\gamma(z)$. If $f(z)\ne0$, then $|x-z|\ge\delta$. Hence, by \eqref{eq:lip}, $h$ and $K$ coincide at all points $z^\alpha(x,z)$, and $T^zh(x)=\mathcal K(x,z)$.
\end{proof}

\subsection{The Fourier--Bessel multiplier and the \texorpdfstring{$L_{2,\gamma}$}{L2} bound}
For $0<\varepsilon<M<\infty$ let
\[
T_{\varepsilon,M}f(x)=\int_{\{\varepsilon<|y|<M\}}T^yf(x)\,K(y)\,d\mu_\gamma(y).
\]
Since $\|T^yf\|_{2,\gamma}\le\|f\|_{2,\gamma}$, Minkowski's inequality shows that $T_{\varepsilon,M}$ is bounded on $L_{2,\gamma}$.

\begin{lemma}\label{lem:trunc}
If $\sup_{0<\varepsilon<M<\infty}\|T_{\varepsilon,M}\|_{L_{2,\gamma}\to L_{2,\gamma}}=A<\infty$, then $\|T_\Omega f\|_{2,\gamma}\le A\|f\|_{2,\gamma}$ for $f\in\mathcal D$.
\end{lemma}

\begin{proof}
Let $f\in\mathcal D$. By Lemma~\ref{lem:pv}, $T_{\varepsilon,M}f(x)\to T_\Omega f(x)$ for every $x$ as $\varepsilon\to0$ and $M\to\infty$. By Fatou's lemma, $\|T_\Omega f\|_{2,\gamma}\le\liminf\|T_{\varepsilon,M}f\|_{2,\gamma}\le A\|f\|_{2,\gamma}$.
\end{proof}

For $\nu>-1/2$ let $j_\nu(t)=\Gamma(\nu+1)(2/t)^\nu J_\nu(t)$ be the normalized Bessel function, with $j_\nu(0)=1$. Put $\nu_i=(\gamma_i-1)/2>-1/2$. We use the following standard facts (see \cite{Levitan1951,Kipriyanov1997}): for $t\ge0$,
\begin{equation}\label{eq:jnu}
|j_{\nu_i}(t)|\le1,\qquad|j_{\nu_i}(t)-1|\le Ct^2,\qquad|j_{\nu_i}(t)|\le Ct^{-\gamma_i/2},\qquad|j_{\nu_i}'(t)|\le C\min\{t,\,t^{-\gamma_i/2}\}.
\end{equation}
The last bound follows from $j_\nu'(t)=-\frac{t}{2(\nu+1)}j_{\nu+1}(t)$ and the decay of $j_{\nu+1}$. For $\xi\in\overline{\Rk}$ and $y\in\Rk$ let
\[
\mathbf j(\xi,y)=\prod_{i=1}^kj_{\nu_i}(\xi_iy_i)\;e^{-i\xi''\cdot y''},\qquad F_Bf(\xi)=\int f(y)\,\mathbf j(\xi,y)\,d\mu_\gamma(y).
\]
The mixed Fourier--Bessel transform $F_B$ is a multiple of a unitary operator on $L_{2,\gamma}$, being a tensor product of Hankel transforms and a Fourier transform. We have
\begin{equation}\label{eq:FBshift}
F_B(T^yf)(\xi)=\mathbf j(\xi,y)\,F_Bf(\xi),\qquad f\in L_{1,\gamma}\cap L_{2,\gamma}.
\end{equation}
Indeed, $T^y$ is a product of one-dimensional Bessel translations in $x_1,\dots,x_k$ and the ordinary translation $x''\mapsto x''-y''$. In the Euclidean variables, the change of variables $x''\mapsto x''+y''$ produces the factor $e^{-i\xi''\cdot y''}$. In each Bessel variable, the one-dimensional translation is self-adjoint with respect to $s^{\gamma_i}ds$, because the kernel $K_{\gamma_i}$ of Lemma~\ref{lem:kernel} is symmetric, and the product formula
\[
\int_0^\pi j_{\nu_i}\big(\lambda(s,t)_\alpha\big)\,d\nu_{\gamma_i}(\alpha)=j_{\nu_i}(\lambda s)\,j_{\nu_i}(\lambda t)
\]
gives the factor $j_{\nu_i}(\xi_iy_i)$. Multipliers of $F_B$ were studied by Kipriyanov and Lyakhov \cite{KipLya97,Lyakhov97}.

\begin{proposition}\label{prop:H}
Let $\Omega\in L^\infty(S_+)$ satisfy \eqref{eq:cancel}. Then
\[
\sup_{0<\varepsilon<M<\infty}\|T_{\varepsilon,M}\|_{L_{2,\gamma}\to L_{2,\gamma}}\le C\,\|\Omega\|_{L^\infty(S_+)},
\]
with $C$ depending only on $n,k,\gamma$. In particular, $\|T_\Omega f\|_{2,\gamma}\le C\|\Omega\|_\infty\|f\|_{2,\gamma}$ for $f\in\mathcal D$, for every Lipschitz $\Omega$ satisfying \eqref{eq:cancel}, all $1\le k\le n$ and all $\gamma\in(0,\infty)^k$.
\end{proposition}

\begin{proof}
Let $K_{\varepsilon,M}=K\mathbf 1_{\{\varepsilon<|y|<M\}}\in L_{1,\gamma}$. By Fubini's theorem and \eqref{eq:FBshift}, $F_B(T_{\varepsilon,M}f)=m_{\varepsilon,M}\,F_Bf$ for $f\in L_{1,\gamma}\cap L_{2,\gamma}$, where
\[
m_{\varepsilon,M}(\xi)=\int K_{\varepsilon,M}(y)\,\mathbf j(\xi,y)\,d\mu_\gamma(y).
\]
By Plancherel's theorem it suffices to show $|m_{\varepsilon,M}(\xi)|\le C\|\Omega\|_\infty$ for all $\xi\ne0$ and all $\varepsilon<M$. The substitution $y\mapsto y/|\xi|$ and the homogeneity of $K$ and $\mu_\gamma$ give $m_{\varepsilon,M}(\xi)=m_{|\xi|\varepsilon,|\xi|M}(\xi/|\xi|)$, so we may assume $|\xi|=1$.

In polar coordinates, using \eqref{eq:cancel} to subtract $\mathbf 1_{(0,1)}(r)$,
\[
m_{\varepsilon,M}(\xi)=\int_{S_+}\Omega(\theta)\,I_\theta\,\theta^\gamma\,d\sigma(\theta),\qquad I_\theta=\int_\varepsilon^M\big(\Phi_\theta(r)-\mathbf 1_{(0,1)}(r)\big)\frac{dr}r,
\]
where
\[
\Phi_\theta(r)=\prod_{i=1}^kj_{\nu_i}(ra_i)\,e^{-irb},\qquad a_i=\xi_i\theta_i\ge0,\qquad b=\xi''\cdot\theta''.
\]
Let $A=\max\{a_1,\dots,a_k,|b|\}\le1$. The set of $\theta$ with $A=0$ has measure zero, and we ignore it. (If $n=1$, then $S_+=\{1\}$ and \eqref{eq:cancel} forces $\Omega=0$; we assume $n\ge2$.) We claim $|I_\theta|\le C(1+\log(1/A))$, uniformly in $\varepsilon,M$.
\begin{itemize}
\item \emph{$r\le1$.} By \eqref{eq:jnu}, $|\Phi_\theta(r)-1|\le C(r^2A^2+rA)\le Cr$, so this part is $O(1)$.
\item \emph{$1\le r\le1/A$.} Here $|\Phi_\theta|\le1$, so this part is at most $\log(1/A)$.
\item \emph{$r\ge1/A$, first case: $a_i\ge A/2$ for some $i$.} By \eqref{eq:jnu}, $|\Phi_\theta(r)|\le C(rA/2)^{-\gamma_i/2}$, and $\int_{1/A}^\infty(rA)^{-\gamma_i/2}\,dr/r\le C$.
\item \emph{$r\ge1/A$, second case: $a_i<A/2$ for all $i$, hence $A=|b|$.} Let $g(r)=\prod_ij_{\nu_i}(ra_i)$, and integrate $e^{-irb}$ by parts on $[\max(\varepsilon,1/A),M]$. The boundary terms are at most $2A/|b|=2$. The remaining integral is at most
\[
\frac1{|b|}\int_{1/A}^\infty\Big(\frac{|g'(r)|}r+\frac{|g(r)|}{r^2}\Big)dr\le\frac1{|b|}\Big(\sum_ia_i\int_0^\infty\min\{t,t^{-\gamma_i/2}\}\frac{dt}t+A\Big)\le C,
\]
by \eqref{eq:jnu} and $a_i\le|b|$.
\end{itemize}
Hence
\[
|m_{\varepsilon,M}(\xi)|\le C\|\Omega\|_\infty\int_{S_+}\big(1+\log^+(1/A_\xi(\theta))\big)\,d\sigma(\theta).
\]
Since $|\xi|=1$, either $\xi_i\ge n^{-1/2}$ for some $i\le k$, and then $A_\xi(\theta)\ge n^{-1/2}\theta_i$; or $|\xi''|\ge n^{-1/2}$, and then $A_\xi(\theta)\ge n^{-1/2}|e\cdot\theta|$ with $e=(0,\xi''/|\xi''|)\in S^{n-1}$. In both cases the integral is bounded by a constant depending only on $n$, because $\int_{S^{n-1}}\log^+(1/|e\cdot\theta|)\,d\sigma(\theta)$ is finite and independent of $e\in S^{n-1}$. The last statement follows from Lemma~\ref{lem:trunc}.
\end{proof}

Since $\mathcal D$ is dense in $L_{2,\gamma}$, $T_\Omega$ extends to a bounded operator on $L_{2,\gamma}$, still denoted $T_\Omega$.

\begin{remark}\label{rem:otherroutes}
There are other routes to the $L_{2,\gamma}$ bound, each with additional information.
\begin{enumerate}[(i)]
\item If all $\gamma_i$ are integers, write $\mathbb{R}^Q=\prod_i\mathbb{R}^{\gamma_i+1}\times\mathbb{R}^{n-k}$ and $\tilde f(\xi)=f(|\xi_1|,\dots,|\xi_k|,\xi'')$. Then $\|\tilde f\|_{L^2(\mathbb{R}^Q)}^2=\prod_i|S^{\gamma_i}|\,\|f\|_{2,\gamma}^2$, $T^yf(x)$ is the average of $\tilde f(\xi-\zeta)$ over $\zeta=(y_1\omega_1,\dots,y_k\omega_k,y'')$ with $\omega_i$ uniform on $S^{\gamma_i}$, for any $\xi$ with $|\xi_i|=x_i$ \cite{Kipriyanov1997}, and $T_{\varepsilon,M}$ becomes a truncated Calder\'on--Zygmund operator on $\mathbb{R}^Q$ with angular part $\tilde\Omega(\eta)=\Omega(|\eta_1|,\dots,|\eta_k|,\eta'')$, which has mean zero on $S^{Q-1}$ by \eqref{eq:cancel}.
\item For $k=1$, Kipriyanov and Klyuchantsev \cite[Section~4, Theorem~2]{Klyuchantsev1970} proved $L_{p,\gamma}$ bounds, $1<p<\infty$, for $\Omega$ satisfying \eqref{eq:cancel} and $\int_{S_+}|\Omega|^q\theta_1^{\gamma}\,d\sigma<\infty$ for some $q>1$; see also \cite{Klyuchantsev1970a}.
\item For kernels odd in the Euclidean variables, the method of rotations gives $L_{p,\gamma}$ bounds that are uniform in $\gamma$; see Proposition~\ref{prop:odd} below.
\end{enumerate}
\end{remark}

\section{\texorpdfstring{$B$}{B}-singular integrals on weighted variable exponent spaces}\label{sec:sing}

\begin{lemma}\label{lem:CZO}
$T_\Omega$ is a Calder\'on--Zygmund operator on $X$ with the kernel $\mathcal K$. That is, for every $f\in L_{2,\gamma}$ with bounded support, \eqref{eq:repr} holds for a.e.\ $x\notin\operatorname{supp}f$. Here $\operatorname{supp}f$ denotes the closed essential support of $f$.
\end{lemma}

\begin{proof}
First let $f$ be bounded with bounded support. Fix $\delta>0$ and let $U_\delta=\{x:\operatorname{dist}(x,\operatorname{supp}f)>\delta\}$. Extend $f$ by $0$ to $\mathbb{R}^n$ and let $f_m$ be the restrictions to $\Rk$ of its mollifications at scales $<\delta/2$, $m\to\infty$. Then $f_m\in\mathcal D$, $\operatorname{supp}f_m$ lies in the $\delta/2$-neighbourhood of $\operatorname{supp}f$, and $f_m\to f$ in $L_{2,\gamma}$. For $x\in U_\delta$, \eqref{eq:repr} holds for $f_m$ by Lemma~\ref{lem:pv}. By \eqref{eq:size}, $\mathcal K(x,\cdot)$ is bounded on $\{z:|x-z|\ge\delta/2\}$. Since all $f_m$ are supported in a fixed bounded set, $\int\mathcal K(x,z)f_m(z)\,d\mu_\gamma(z)\to\int\mathcal K(x,z)f(z)\,d\mu_\gamma(z)$. On the other hand, $T_\Omega f_m\to T_\Omega f$ in $L_{2,\gamma}$, hence a.e.\ along a subsequence. So \eqref{eq:repr} holds for a.e.\ $x\in U_\delta$. Let $\delta\to0$.

Now let $f\in L_{2,\gamma}$ have bounded support, and put $f_N=f\,\mathbf 1_{\{|f|\le N\}}$. Then $f_N$ is bounded, $\operatorname{supp}f_N\subset\operatorname{supp}f$, and $f_N\to f$ in $L_{2,\gamma}$. Hence $T_\Omega f_N\to T_\Omega f$ a.e.\ along a subsequence. For $x\in U_\delta$, $\mathcal K(x,\cdot)$ is bounded on $\operatorname{supp}f$ by \eqref{eq:size}, and $f$ is $\mu_\gamma$-integrable on the bounded set $\operatorname{supp}f$ by the Cauchy--Schwarz inequality. So $\int\mathcal K(x,z)f_N(z)\,d\mu_\gamma(z)\to\int\mathcal K(x,z)f(z)\,d\mu_\gamma(z)$ by dominated convergence.
\end{proof}

By Theorem~\ref{thm:CZkernel}, the kernel $\mathcal K$ satisfies the standard size and Lipschitz smoothness estimates on $X$; in particular, its modulus of continuity $\omega(t)=Ct$ satisfies the Dini condition $\int_0^1\omega(t)\,dt/t<\infty$. Together with Proposition~\ref{prop:H}, $T_\Omega$ is a Calder\'on--Zygmund operator on the space of homogeneous type $X$ in the sense of \cite{AV14,Lorist21}.

\begin{proposition}[Sparse domination]\label{prop:sparse}
There are $0<\eta<1$, $C>0$ and finitely many dyadic systems $\mathscr D^1,\dots,\mathscr D^m$ on $X$ with the following property. For every bounded $f$ with bounded support there are $\eta$-sparse families $\mathcal S_j\subset\mathscr D^j$ such that
\[
|T_\Omega f(x)|\le C\sum_{j=1}^m\sum_{P\in\mathcal S_j}\Big(\frac1{|P|_\gamma}\int_P|f|\,d\mu_\gamma\Big)\mathbf 1_P(x)\qquad\text{for a.e. }x .
\]
Here a family $\mathcal S$ is $\eta$-sparse if for every $P\in\mathcal S$ there is $E_P\subset P$ with $|E_P|_\gamma\ge\eta|P|_\gamma$, the sets $E_P$, $P\in\mathcal S$, being pairwise disjoint.
\end{proposition}

\begin{proof}
This is \cite[Theorem~6.1]{Lorist21}, applied with $p_0=2$. Its hypotheses are: $T_\Omega$ is bounded from $L_{2,\gamma}$ to $L_{2,\gamma}^{\,\infty}$, which follows from Proposition~\ref{prop:H}; the kernel satisfies Dini-type size and smoothness conditions normalized by $\mu_\gamma(B(x,|x-z|))$, which is Theorem~\ref{thm:CZkernel}; and the representation \eqref{eq:repr} holds for $f\in L_{2,\gamma}$ with bounded support, which is Lemma~\ref{lem:CZO}. The weak type estimates needed in the proof (for $T_\Omega$ and for its grand maximal truncation operator) are established in \cite{Lorist21} from these hypotheses. The sparse family produced there is contained in the union of finitely many dyadic systems of Hyt\"onen and Kairema \cite{HK12}; splitting it according to these systems gives the families $\mathcal S_j$.
\end{proof}

\begin{theorem}\label{thm:main}
Let $p\in\mathcal P^{\log}$ with $1<p^-\le p^+<\infty$, and let $w\in A_{p(\cdot)}(\mu_\gamma)$. Then $T_\Omega$ extends to a bounded operator on $L_{p(\cdot),\gamma}(w)$:
\[
\|(T_\Omega f)\,w\|_{p(\cdot),\gamma}\le C\,\|f\,w\|_{p(\cdot),\gamma}.
\]
The constant $C$ depends on $n,k,\gamma,\Omega$, $p$ and the $A_{p(\cdot)}$ constant of $w$. The extension agrees with the $L_{2,\gamma}$ extension on $L_{2,\gamma}\cap L_{p(\cdot),\gamma}(w)$.
\end{theorem}

\begin{proof}
Let $f$ be bounded with bounded support. Let $h$ be measurable with $\|h\|_{p'(\cdot),\gamma}\le1$, and put $g=|h|w$. Each dyadic cube $P$ of \cite{HK12} is contained in a ball $B_P$ with $|B_P|_\gamma\le C|P|_\gamma$. Hence $|P|_\gamma^{-1}\int_P|f|\,d\mu_\gamma\le C\,\widetilde Mf(y)$ for every $y\in P$, and similarly for $g$. By Proposition~\ref{prop:sparse} and sparseness,
\begin{align*}
\int|T_\Omega f|\,g\,d\mu_\gamma&\le C\sum_{j=1}^m\sum_{P\in\mathcal S_j}\Big(\frac1{|P|_\gamma}\int_P|f|\,d\mu_\gamma\Big)\Big(\frac1{|P|_\gamma}\int_Pg\,d\mu_\gamma\Big)|P|_\gamma\\
&\le\frac C\eta\sum_{j=1}^m\sum_{P\in\mathcal S_j}\int_{E_P}\widetilde Mf\;\widetilde Mg\,d\mu_\gamma\le\frac{Cm}\eta\int\widetilde Mf\;\widetilde Mg\,d\mu_\gamma .
\end{align*}
By H\"older's inequality and Theorem~\ref{thm:CC}, applied to $w\in A_{p(\cdot)}(\mu_\gamma)$ and to $w^{-1}\in A_{p'(\cdot)}(\mu_\gamma)$ (recall $p'\in\mathcal P^{\log}$),
\[
\int\widetilde Mf\;\widetilde Mg\,d\mu_\gamma\le2\,\|(\widetilde Mf)w\|_{p(\cdot),\gamma}\,\|(\widetilde Mg)w^{-1}\|_{p'(\cdot),\gamma}\le C\,\|fw\|_{p(\cdot),\gamma}\,\|h\|_{p'(\cdot),\gamma}\le C\,\|fw\|_{p(\cdot),\gamma}.
\]
Since $\int|T_\Omega f|\,w\,|h|\,d\mu_\gamma=\int|T_\Omega f|\,g\,d\mu_\gamma$, the norm conjugate formula \eqref{eq:dual} gives $\|(T_\Omega f)w\|_{p(\cdot),\gamma}\le C\|fw\|_{p(\cdot),\gamma}$.

Finally, bounded functions with bounded support are dense in $L_{p(\cdot),\gamma}(w)$. Indeed, if $fw\in L_{p(\cdot),\gamma}$ and $f_N=f\,\mathbf 1_{\{|f|\le N,\ |x|<N\}}$, then $\varrho_{p(\cdot),\gamma}((f-f_N)w/\lambda)\to0$ for every $\lambda>0$ by dominated convergence, since $p^+<\infty$; hence $\|(f-f_N)w\|_{p(\cdot),\gamma}\to0$ \cite[Section~2.1]{Diening2011}. This gives the bounded extension. Both extensions are limits of $T_\Omega f_N$, so they agree on $L_{2,\gamma}\cap L_{p(\cdot),\gamma}(w)$.
\end{proof}

\begin{cor}\label{cor:constantsing}
Let $1<p<\infty$ and $v\in A_p(\mu_\gamma)$. Then $T_\Omega$ is bounded on $L_p(v\,d\mu_\gamma)$.
\end{cor}

\begin{proof}
Apply Theorem~\ref{thm:main} with constant $p$ and $w=v^{1/p}$; see Section~\ref{sec:varexp}.
\end{proof}

\begin{remark}\label{rem:powerweights}
For example, let $v(x)=\prod_{i=1}^kx_i^{\beta_i}$. Using Lemma~\ref{lem:ballmeasure} and the product structure of balls and of $\mu_\gamma$, one checks that $v\in A_p(\mu_\gamma)$ if and only if $-(1+\gamma_i)<\beta_i<(1+\gamma_i)(p-1)$ for every $i$. This is the analogue of the classical condition for power weights in dimension $1+\gamma_i$. The class $A_p(\mu_\gamma)$ contains non-radial weights and is not restricted to power weights.
\end{remark}

\subsection{Riesz--Bessel transforms}
Let $k<n$. We say that $\Omega$ is odd in the Euclidean variables if $\Omega(\theta',-\theta'')=-\Omega(\theta',\theta'')$ for $(\theta',\theta'')\in S_+$. Such $\Omega$ satisfies \eqref{eq:cancel} automatically, since $\theta^\gamma$ depends only on $\theta'$. For $k<j\le n$, the Riesz--Bessel transform in the direction $x_j$ is
\[
R_jf(x)=\mathrm{p.v.}\int_{\Rk}T^yf(x)\,\frac{y_j}{|y|^{Q+1}}\,d\mu_\gamma(y),
\]
that is, $R_j=T_\Omega$ with $\Omega(\theta)=\theta_j$. This $\Omega$ is Lipschitz and odd in the Euclidean variables. Similarly, $\Omega(\theta)=P(\theta)$ for a homogeneous polynomial $P$ that is odd in $\theta''$ gives higher order Riesz--Bessel transforms (cf.\ \cite{Ekinciozlu1997,Ekinciozlu2005}).

\begin{cor}\label{cor:Riesz}
Let $k<n$, $p\in\mathcal P^{\log}$ with $1<p^-\le p^+<\infty$, and $w\in A_{p(\cdot)}(\mu_\gamma)$. Then for $k<j\le n$,
\[
\|(R_jf)\,w\|_{p(\cdot),\gamma}\le C\,\|f\,w\|_{p(\cdot),\gamma}.
\]
The same holds for $T_\Omega$ whenever $\Omega$ is Lipschitz on $S_+$ and odd in the Euclidean variables.
\end{cor}

\begin{proof}
This is Theorem~\ref{thm:main}, since such $\Omega$ satisfies \eqref{eq:cancel}.
\end{proof}

For kernels odd in the Euclidean variables there is a second, independent proof of the unweighted bounds, which also covers rough $\Omega$.

\begin{proposition}\label{prop:odd}
Let $k<n$, $\gamma\in(0,\infty)^k$, and let $\Omega\in L^1(S_+,\theta^\gamma d\sigma)$ be odd in the Euclidean variables. Then for $1<p<\infty$,
\[
\sup_{0<\varepsilon<M<\infty}\|T_{\varepsilon,M}\|_{L_{p,\gamma}\to L_{p,\gamma}}\le\tfrac12\,C_p\,\|\Omega\|_{L^1(S_+,\,\theta^\gamma d\sigma)},
\]
where $C_p=\sup_{0<\varepsilon<M<\infty}\|H_{\varepsilon,M}\|_{L^p(\mathbb{R})\to L^p(\mathbb{R})}$ for the truncated Hilbert transforms $H_{\varepsilon,M}F(\tau)=\int_{\{\varepsilon<|r|<M\}}F(\tau-r)\,\frac{dr}r$ \textup{(}normalized without the factor $1/\pi$\textup{)}. This bound is independent of $\gamma$.
\end{proposition}

\begin{proof}
By Lemma~\ref{lem:commute}, $T_{\varepsilon,M}f(x)=\int T^zK_{\varepsilon,M}(x)\,f(z)\,d\mu_\gamma(z)$ with $K_{\varepsilon,M}=K\mathbf 1_{\{\varepsilon<|y|<M\}}$, which is the form of the truncated operators used in \cite{EkRot}. The integrability assumption of Lemma~\ref{lem:commute} holds for $f\in L_{p,\gamma}$ with bounded support, since $K_{\varepsilon,M}$ is bounded with bounded support. The claim is then the case $l=0$ (no commutator) of the method of rotations for the generalized translation in real dimension \cite[Theorem~B]{EkRot}, with $m=n-k$ Euclidean and $N=k$ Bessel variables (there the Euclidean variables are written first).
\end{proof}

\section{Fractional operators}\label{sec:frac}

Let $0<\alpha<Q$. Following \cite{Guliyev2003}, we define the fractional $B$-maximal operator and the $B$-Riesz potential by
\begin{align*}
&M^\gamma_\alpha f(x)=\sup_{r>0}\frac1{|B(0,r)|_\gamma^{1-\alpha/Q}}\int_{B(0,r)}T^y|f|(x)\,d\mu_\gamma(y),\\
&I^\gamma_\alpha f(x)=\int_{\Rk}T^yf(x)\,|y|^{\alpha-Q}\,d\mu_\gamma(y).
\end{align*}
On $X$ we use, for $0\le\eta<1$, the operators of \cite{CruzUribeShukla2018}:
\begin{align*}
&M_\eta f(x)=\sup_{B\ni x}\mu_\gamma(B)^{\eta-1}\int_B|f|\,d\mu_\gamma,\\
&I_\eta f(x)=\int_{\Rk}\frac{f(z)}{\mu_\gamma\big(B(x,|x-z|)\big)^{1-\eta}}\,d\mu_\gamma(z),
\end{align*}
the supremum being over balls of $X$ containing $x$.

\begin{lemma}\label{lem:fracpointwise}
Let $0<\alpha<Q$ and $\eta=\alpha/Q$. For all $f\in L^1_{\rm loc}(\Rk,\mu_\gamma)$ and $x\in\Rk$,
\[
M^\gamma_\alpha f(x)\le C\,M_\eta f(x),\qquad I^\gamma_\alpha|f|(x)\le C\,I_\eta|f|(x),
\]
with $C$ depending only on $n$, $k$, $\gamma$ and $\alpha$.
\end{lemma}

\begin{proof}
Write $A_rf(x)=|B(x,r)|_\gamma^{-1}\int_{B(x,r)}|f|\,d\mu_\gamma$. By \eqref{eq:keyavg},
\[
\int_{B(0,r)}T^y|f|(x)\,d\mu_\gamma(y)\le C\,r^QA_rf(x).
\]
\emph{Fractional maximal operator.} By this and $|B(0,r)|_\gamma=\omega_{n,k,\gamma}r^Q$, the expression in the definition of $M^\gamma_\alpha f(x)$ is at most $Cr^\alpha A_rf(x)$. By Lemma~\ref{lem:reverse}(i), $r^\alpha\le C|B(x,r)|_\gamma^{\alpha/Q}$. Hence it is at most $C|B(x,r)|_\gamma^{\eta-1}\int_{B(x,r)}|f|\,d\mu_\gamma\le CM_\eta f(x)$.

\emph{Riesz potential.} Since $|y|^{\alpha-Q}=(Q-\alpha)\int_0^\infty r^{\alpha-Q-1}\chi_r(y)\,dr$, Tonelli's theorem and \eqref{eq:keyavg} give
\begin{align*}
I^\gamma_\alpha|f|(x)&=(Q-\alpha)\int_0^\infty r^{\alpha-Q-1}\int_{B(0,r)}T^y|f|(x)\,d\mu_\gamma(y)\,dr\\
&\le C\int_{\Rk}|f(z)|\int_{|x-z|}^\infty\frac{r^{\alpha-1}}{|B(x,r)|_\gamma}\,dr\,d\mu_\gamma(z).
\end{align*}
Put $d=|x-z|$. By Lemma~\ref{lem:reverse}(i), $r^{\alpha}\le C|B(x,r)|_\gamma^{\eta}$, and by Lemma~\ref{lem:reverse}(ii), $|B(x,r)|_\gamma\ge c(r/d)^n|B(x,d)|_\gamma$ for $r\ge d$. Since $\eta-1<0$,
\[
\int_d^\infty\frac{r^{\alpha-1}}{|B(x,r)|_\gamma}\,dr\le C\int_d^\infty|B(x,r)|_\gamma^{\eta-1}\frac{dr}r\le C|B(x,d)|_\gamma^{\eta-1}\int_d^\infty\Big(\frac rd\Big)^{-n(1-\eta)}\frac{dr}r=C'|B(x,d)|_\gamma^{\eta-1}.\qedhere
\]
\end{proof}

\begin{theorem}\label{thm:fracmax}
Let $0<\alpha<Q$, $p\in\mathcal P^{\log}$ with $1<p^-\le p^+\le Q/\alpha$, and define $q$ by $\frac1{q(x)}=\frac1{p(x)}-\frac\alpha Q$. Then
\[
\|M^\gamma_\alpha f\|_{q(\cdot),\gamma}\le C\,\|f\|_{p(\cdot),\gamma}\qquad\text{for all }f\in L_{p(\cdot),\gamma}.
\]
\end{theorem}

\begin{proof}
With $\eta=\alpha/Q$, the hypotheses are those of \cite[Theorem 1.1]{CruzUribeShukla2018}, which gives $\|M_\eta f\|_{q(\cdot),\gamma}\le C\|f\|_{p(\cdot),\gamma}$; the choice of the base point in the decay condition is immaterial (Section~\ref{sec:varexp}). Apply Lemma~\ref{lem:fracpointwise}.
\end{proof}

\begin{theorem}[Sobolev-type theorem]\label{thm:Riesz}
Let $0<\alpha<Q$, and let $p\in\mathcal P^{\log}$ with $1<p^-\le p^+<Q/\alpha$. Define $q$ by $\frac1{q(x)}=\frac1{p(x)}-\frac\alpha Q$. Then
\[
\|I^\gamma_\alpha f\|_{q(\cdot),\gamma}\le C\,\|f\|_{p(\cdot),\gamma}\qquad\text{for all }f\in L_{p(\cdot),\gamma}.
\]
If instead $p^-=1$ (and $p^+<Q/\alpha$), then $\sup_{t>0}t\,\|\chi_{\{|I^\gamma_\alpha f|>t\}}\|_{q(\cdot),\gamma}\le C\|f\|_{p(\cdot),\gamma}$.
\end{theorem}

\begin{proof}
By Lemmas~\ref{lem:ballmeasure} and~\ref{lem:reverse}(iii), $X$ is a reverse doubling space of homogeneous type. By Lemma~\ref{lem:p1p}, $p$ and $1/p$ satisfy the log-H\"older conditions simultaneously, so the hypotheses of \cite[Theorems 1.3 and 1.4]{CruzUribeShukla2018} hold with $\eta=\alpha/Q$. They give the strong and weak type bounds for $I_\eta$. Since $|I^\gamma_\alpha f|\le I^\gamma_\alpha|f|\le C\,I_\eta|f|$ by Lemma~\ref{lem:fracpointwise}, the claims follow. In particular, $I^\gamma_\alpha f(x)$ is finite for a.e.\ $x$.
\end{proof}

\begin{remark}
For constant $p$, Theorem~\ref{thm:Riesz} recovers the sufficiency part of the Hardy--Littlewood--Sobolev theorem for $B$-Riesz potentials, $\|I^\gamma_\alpha f\|_{L_{q,\gamma}}\lesssim\|f\|_{L_{p,\gamma}}$, $1/q=1/p-\alpha/Q$, together with the weak type estimate at $p=1$; for $k=1$ this is due to Guliyev \cite{Guliyev2003}, whose theorem also contains the necessity of the relation between $p$ and $q$. The exponent $Q=n+|\gamma|$ is the homogeneous dimension of $\mu_\gamma$; it appears because $\mu_\gamma$ is lower $Q$-regular (Lemma~\ref{lem:reverse}(i)), although it is not upper $Q$-regular.
\end{remark}

\section{Concluding remarks}\label{sec:remarks}

\begin{remark}
The geometry of the generalized translation enters only through the angular estimate of Lemma~\ref{lem:angular} and the elementary inequalities \eqref{eq:lip}. Its upper half, combined with the growth estimate of Lemma~\ref{lem:reverse}(ii), turns size and smoothness of $K$ into Calder\'on--Zygmund estimates on $X$ through the dyadic sum \eqref{eq:dyadic}, and gives $M_\gamma\lesssim\widetilde M$ and the fractional dominations. The lower half is needed only for the reverse inequality $\widetilde M\lesssim M_\gamma$, that is, for the necessity of $A_{p(\cdot)}(\mu_\gamma)$ in Theorem~\ref{thm:weighted}.
\end{remark}

\begin{remark}
The sparse bound of Proposition~\ref{prop:sparse} gives more than Theorem~\ref{thm:main}. In particular, for constant $p$ it gives the bound $\|T_\Omega\|_{L_p(v\,d\mu_\gamma)}\le C[v]_{A_p(\mu_\gamma)}^{\max(1,1/(p-1))}$ \cite{AV14,Lorist21}. We do not discuss whether this exponent is sharp for $T_\Omega$.
\end{remark}

\begin{remark}
Natural further questions are the following.
\begin{enumerate}[(i)]
\item Is $w\in A_{p(\cdot)}(\mu_\gamma)$ also necessary for the boundedness of the Riesz--Bessel transforms on $L_{p(\cdot),\gamma}(w)$, as in the Euclidean case?
\item Boundedness of commutators $[b,T_\Omega]$ and $[b,I^\gamma_\alpha]$ with $b\in BMO(\mu_\gamma)$, of the maximal truncations $\sup_{\varepsilon}|T_{\varepsilon,\infty}f|$, and two-weight estimates for $I^\gamma_\alpha$, on $L_{p(\cdot),\gamma}(w)$.
\item Riesz--Bessel transforms in the Bessel directions $x_i$, $i\le k$. Their kernels are not of the form $\Omega(y/|y|)|y|^{-Q}$ with \eqref{eq:cancel}: they are defined through the odd generalized translation, and are not covered here.
\item The behaviour of the generalized translation $T^y$ itself on $L_{p(\cdot),\gamma}$, in particular estimates for band-limited functions in the spirit of \cite{Diening2011}, which require Bessel analogues of Peetre maximal functions.
\end{enumerate}
\end{remark}

\end{document}